\documentclass[11pt,a4paper]{article}
\usepackage{xcolor}
\usepackage[T1]{fontenc}
\usepackage{lmodern}
\usepackage[margin=25mm]{geometry}
\usepackage{amsmath,amssymb,amsthm,mathtools,microtype}
\usepackage{enumitem,aliascnt}
\usepackage[colorlinks=true,allcolors=blue,pdfencoding=auto]{hyperref}
\usepackage[nameinlink,noabbrev,capitalize]{cleveref}
\numberwithin{equation}{section}
\newtheorem{theorem}{Theorem}[section]
\newaliascnt{lemma}{theorem}
\newtheorem{lemma}[lemma]{Lemma}
\aliascntresetthe{lemma}
\newaliascnt{corollary}{theorem}
\newtheorem{corollary}[corollary]{Corollary}
\aliascntresetthe{corollary}
\newaliascnt{proposition}{theorem}
\newtheorem{proposition}[proposition]{Proposition}
\aliascntresetthe{proposition}
\newaliascnt{conjecture}{theorem}
\newtheorem{conjecture}[conjecture]{Conjecture}
\aliascntresetthe{conjecture}
\theoremstyle{definition}
\newaliascnt{claim}{theorem}
\newtheorem{claim}[claim]{Claim}
\aliascntresetthe{claim}

\newenvironment{claimproof}{\begin{proof}}{\end{proof}}

\crefname{theorem}{Theorem}{Theorems}
\crefname{conjecture}{Conjecture}{Conjectures}
\crefname{corollary}{Corollary}{Corollaries}
\crefname{lemma}{Lemma}{Lemmas}
\crefname{proposition}{Proposition}{Propositions}
\crefname{claim}{Claim}{Claims}

\allowdisplaybreaks[2]
\title{\fontsize{14pt}{20pt}\selectfont
Rainbow matchings and the rainbow Hilton--Milner theorem\\
for uniform hypergraphs}

\author{Cheng Chi$^\ast$
\and Hongliang Lu$^\dagger$
\and Shuang Sun$^\ast$
\and Yan Wang$^\ast$}
\date{December 23, 2026}
\hypersetup{pdftitle={Rainbow matchings and the rainbow Hilton--Milner theorem for uniform hypergraphs},pdfauthor={Cheng Chi, Hongliang Lu, Shuang Sun, Yan Wang}}

\begin{document}
\maketitle
\begingroup
\renewcommand{\thefootnote}{\fnsymbol{footnote}}
\footnotetext[1]{School of Mathematical Sciences, Shanghai Jiao Tong University, 800 Dongchuan Road, Shanghai 200240, China.
  Supported by National Key Research and Development Program of China under grant No. 2022YFA1006400, National Natural Science Foundation of China No. 12571376 and Shanghai Institute for Mathematics and Interdisciplinary Sciences, SIMIS.
  Emails: chengchi@sjtu.edu.cn (C. Chi), chocolatesun@sjtu.edu.cn (S. Sun) and yan.w@sjtu.edu.cn (Y. Wang).}
\footnotetext[2]{School of Mathematics and Statistics, Xi'an Jiaotong University, Xi'an, Shaanxi 710049, China.
  Supported by the National Key Research and Development Program of China under grant No.~2023YFA1010203.
  Email: luhongliang@mail.xjtu.edu.cn.}
\endgroup

\begin{abstract}
        A rainbow matching in $s+1$ families $\mathcal F_1,\ldots,\mathcal F_{s+1}\subseteq\binom{[n]}k$ consists of $s+1$ pairwise disjoint edges, one from each family.
        A common $s$-cover is an $s$-set meeting every edge of every family.
        Fix an integer $k\ge3$ and let $s$ be sufficiently large in terms of $k$.
        For $n\ge k(s+1)$, we prove that if the families have no rainbow matching and satisfy
        \[
                |\mathcal F_i|\ge\binom{k(s+1)-1}k
                \text{ and }
                |\mathcal F_i|>\binom nk-\binom{n-s}k-\binom{n-s-k}{k-1}+1
        \]
        for every $i\in[s+1]$, then either the families have a unique common $s$-cover or $\mathcal F_1=\cdots=\mathcal F_{s+1}=\binom Qk$ for some $(k(s+1)-1)$-set $Q\subseteq[n]$.
        Moreover, both bounds are sharp as $n$ varies.
        As a first corollary, we settle the rainbow Erd\H{o}s matching conjecture of Aharoni and Howard and of Huang, Loh and Sudakov in this range and characterize all extremal systems.
        As a second corollary, we resolve the rainbow Hilton--Milner conjecture of Lu, Wang and Yu in the same range.
\end{abstract}

\section{Introduction}\label{sec:introduction}

Write $[n]\coloneqq\{1,\ldots,n\}$ and let $\binom Vk$ denote the family of all $k$-subsets of a finite set $V$.
We view each family $\mathcal F\subseteq\binom{[n]}k$ as a $k$-uniform hypergraph on $[n]$, also called a \emph{$k$-graph}.
For integers $k\ge2$, $s\ge0$ and $n\ge k(s+1)$, let $\mathcal F_1,\ldots,\mathcal F_{s+1}\subseteq\binom{[n]}k$.
We call each $i\in[s+1]$ a \emph{color} and $\mathcal F_i$ the corresponding \emph{color class}.
An edge may belong to several color classes.
A \emph{rainbow matching} consists of pairwise disjoint edges $E_1,\ldots,E_{s+1}$ with $E_i\in\mathcal F_i$ for every $i\in[s+1]$.
An \emph{$s$-cover} of a family is an $s$-set $S\subseteq[n]$ meeting every edge of the family.
We call an $s$-set $S\subseteq[n]$ a \emph{common $s$-cover} if it is an $s$-cover of every color class.

For integers $k\ge2$, $s\ge1$ and $n\ge k(s+1)$, define
\[
        \mathrm{HM}_k(n,s)\coloneqq\binom nk-\binom{n-s}k-\binom{n-s-k}{k-1}+1.
\]
Our main result is the following structural theorem.

\begin{theorem}\label{thm:rainbow-structure}
        Fix an integer $k\ge3$.
        There exists an integer $s_0=s_0(k)$ such that the following holds for all integers $s\ge s_0$ and $n\ge k(s+1)$.
        Let $\mathcal F_1,\ldots,\mathcal F_{s+1}\subseteq\binom{[n]}k$ have no rainbow matching and satisfy
        \[
                |\mathcal F_i|\ge\binom{k(s+1)-1}k
                \text{ and }
                |\mathcal F_i|>\mathrm{HM}_k(n,s)
        \]
        for every $i\in[s+1]$.
        Then one of the following holds.
        \begin{enumerate}[label=\textup{(\roman*)},leftmargin=*,itemsep=0pt]
                \item The families have a unique common $s$-cover.
                \item There is a $(k(s+1)-1)$-set $Q\subseteq[n]$ such that $\mathcal F_1=\cdots=\mathcal F_{s+1}=\binom Qk$.
        \end{enumerate}
\end{theorem}

As shown in \cref{subsec:sharpness}, both lower bounds in \cref{thm:rainbow-structure} are sharp as $n$ varies.

We now turn to the rainbow Erd\H{o}s matching conjecture.
For $Q\subseteq[n]$, the \emph{clique} on $Q$ consists of all $k$-subsets of $Q$, that is, $\binom Qk$.
For $C\subseteq[n]$, the \emph{cover family} $\mathcal A(C)$ consists of all $k$-subsets of $[n]$ meeting $C$, that is, $\mathcal A(C)=\{E\in\binom{[n]}k:E\cap C\ne\emptyset\}$.
Taking all $s+1$ color classes equal to $\binom Qk$ with $|Q|=k(s+1)-1$ gives a system with no rainbow matching.
The same holds if all color classes equal $\mathcal A(S)$ for some $s$-set $S\subseteq[n]$.
For integers $k\ge2$, $s\ge0$ and $n\ge k(s+1)$, the larger of the two sizes is
\[
        D_k(n,s)\coloneqq\max\left\{\binom{k(s+1)-1}k,\ \binom nk-\binom{n-s}k\right\}.
\]
The rainbow Erd\H{o}s matching conjecture asserts that $D_k(n,s)$ is the exact maximum of $\min_{i\in[s+1]}|\mathcal F_i|$ among systems $\mathcal F_1,\ldots,\mathcal F_{s+1}\subseteq\binom{[n]}k$ with no rainbow matching.

\begin{conjecture}[Aharoni and Howard~\cite{AharoniHowardRainbow} and Huang, Loh and Sudakov~\cite{HuangLohSudakov}]\label{conj:rainbow-matching}
        Let $k\ge2$, $s\ge1$ and $n\ge k(s+1)$ be integers.
        If $\mathcal F_1,\ldots,\mathcal F_{s+1}\subseteq\binom{[n]}k$ satisfy $|\mathcal F_i|>D_k(n,s)$ for every $i\in[s+1]$, then $\mathcal F_1,\ldots,\mathcal F_{s+1}$ have a rainbow matching.
\end{conjecture}

A \emph{matching} in a family $\mathcal F$ is a collection of pairwise disjoint edges of $\mathcal F$.
A matching of size $r$ is an \emph{$r$-matching}, and the \emph{matching number} $\nu(\mathcal F)$ is the maximum size of a matching in $\mathcal F$.
Both the clique $\binom Qk$ with $|Q|=k(s+1)-1$ and the cover family $\mathcal A(S)$ with $|S|=s$ have matching number at most $s$.
Taking all $s+1$ color classes equal to a single family $\mathcal F$ in \cref{conj:rainbow-matching} recovers the Erd\H{o}s matching conjecture~\cite{Erdos1965}, which asserts that $|\mathcal F|\le D_k(n,s)$ whenever $\nu(\mathcal F)\le s$.
The cases $s=1$ and $k=2$ of the Erd\H{o}s matching conjecture follow from the Erd\H{o}s--Ko--Rado theorem~\cite{ErdosKoRado1961} and the Erd\H{o}s--Gallai theorem~\cite{ErdosGallai1959}, respectively.
The endpoint $n=k(s+1)$ follows from a theorem of Kleitman~\cite{Kleitman1968}.

Frankl~\cite{Frankl2017NearPerfect} proved the Erd\H{o}s matching conjecture for $s>k$ and $k(s+1)\le n<(k+1/(2k^{2k+1}))(s+1)$.
For $k\ge5$ and $s>101k^3$, Kolupaev and Kupavskii~\cite{KolupaevKupavskii2023} extended this range to $n<(k+1/(100k))(s+1)$.

Bollob\'as, Daykin and Erd\H{o}s~\cite{BDE} proved the Erd\H{o}s matching conjecture for $n\ge2k^3s$.
Huang, Loh and Sudakov~\cite{HuangLohSudakov} proved it for $n>3k^2(s+1)$, and Frankl, \L uczak and Mieczkowska~\cite{FranklLuczakMieczkowska2012} extended it to $n>2k^2s/\log k$.
Frankl~\cite{Frankl2013EMC} showed that $n\ge(2k-1)s+k$ suffices.
For sufficiently large $s$, Frankl and Kupavskii~\cite{FranklKupavskii2022EMC} extended the result to $n\ge(5k-2)s/3$.
Cao, Liu and Zhang~\cite{CLZ} proved it for $n\ge(k+1)s$ when $k$ is fixed and $s$ is sufficiently large.

For $k=3$, Frankl, R\"odl and Ruci\'nski~\cite{FranklRodlRucinski2012} proved the Erd\H{o}s matching conjecture for $n\ge4(s+1)$.
\L uczak and Mieczkowska~\cite{LuczakMieczkowska2014} proved it for all sufficiently large $n$.
Frankl~\cite{Frankl2017ThreeUniform} settled the case $k=3$ for all $n\ge3(s+1)$.
For $k=4$, Frankl, Lu, Ma and Wu~\cite{FranklLuMaWu2026} proved the conjecture for $n\ge5s$ with $n$ sufficiently large.
Hou, Hu and Liu~\cite{HouHuLiu2026} proved it for every $s\ge6004$ and all $n\ge4(s+1)$.
Recently, Chi, Sun and Wang~\cite{CSW2026v2} proved the Erd\H{o}s matching conjecture and classified all equality cases for every fixed $k\ge3$, all sufficiently large $s$ and all $n\ge k(s+1)$.

Aharoni and Howard~\cite{AharoniHowardRainbow} conjectured that a rainbow matching exists whenever each color class has more edges than any subfamily of $\binom{[n]}k$ with matching number at most $s$.
Independently, Huang, Loh and Sudakov~\cite{HuangLohSudakov} proposed \cref{conj:rainbow-matching} with the explicit threshold $D_k(n,s)$.
For $s=1$, \cref{conj:rainbow-matching} follows from results of Pyber~\cite{PyberCrossIntersection} and Matsumoto and Tokushige~\cite{MatsumotoTokushigeCrossIntersection}.
For $k=2$, Aharoni and Howard~\cite{AharoniHowardRainbow} give Meshulam's proof of \cref{conj:rainbow-matching} using the shifting argument of Akiyama and Frankl~\cite{AkiyamaFranklCompleteFactors}.

Huang, Loh and Sudakov~\cite{HuangLohSudakov} established \cref{conj:rainbow-matching} for $n=k(s+1)$ and for $n>3k^2(s+1)$.
Keller and Lifshitz~\cite{KellerLifshitzJunta} proved \cref{conj:rainbow-matching} for $n>C(s)k$, where $C(s)$ is a constant depending only on $s$.
Frankl and Kupavskii~\cite{FranklKupavskiiSimpleJuntas} proved it for $n\ge12k(s+1)\log(\mathrm e^2(s+1))$.
Keevash, Lifshitz, Long and Minzer~\cite{KeevashLifshitzLongMinzer} proved \cref{conj:rainbow-matching} and characterized the extremal systems for $n\ge Ck(s+1)$, where $C$ is an absolute constant.
Kupavskii~\cite{KupavskiiRainbowConcentration} proved \cref{conj:rainbow-matching} for $n>3\mathrm ek(s+1)$ and $s\ge s_\ast$, where $s_\ast$ is an absolute constant.
Lu, Wang and Yu~\cite{LuWangYuRainbowBound} proved it for $n>2k(s+1)$ when $k\ge3$ is fixed and $s$ is sufficiently large.
For $k=3$, Gao, Lu, Ma and Yu~\cite{GaoLuMaYuRainbow} proved \cref{conj:rainbow-matching} for all $n\ge3(s+1)$ with $n$ sufficiently large. 
However, the conjecture remains open in general, despite these progresses.

As a first application of \cref{thm:rainbow-structure}, we deduce \cref{conj:rainbow-matching} for every fixed $k\ge3$ and all sufficiently large $s$, and determine all extremal systems in this range. 

\begin{corollary}\label{cor:rainbow-emc}
        Let $k\ge3$, $s\ge s_0(k)$ and $n\ge k(s+1)$ be integers, where $s_0(k)$ is as in \cref{thm:rainbow-structure}.
        Among all systems $\mathcal F_1,\ldots,\mathcal F_{s+1}\subseteq\binom{[n]}k$ with no rainbow matching, the maximum of $\min_{i\in[s+1]}|\mathcal F_i|$ is $D_k(n,s)$.
        Moreover, if $\mathcal F_1,\ldots,\mathcal F_{s+1}\subseteq\binom{[n]}k$ have no rainbow matching and satisfy $|\mathcal F_i|\ge D_k(n,s)$ for every $i\in[s+1]$, then one of the following holds.
        \begin{enumerate}[label=\textup{(\roman*)},leftmargin=*,itemsep=0pt]
                \item $D_k(n,s)=\binom nk-\binom{n-s}k$ and $\mathcal F_1=\cdots=\mathcal F_{s+1}=\mathcal A(S)$ for some $s$-set $S\subseteq[n]$.
                \item $D_k(n,s)=\binom{k(s+1)-1}k$ and $\mathcal F_1=\cdots=\mathcal F_{s+1}=\binom Qk$ for some $(k(s+1)-1)$-set $Q\subseteq[n]$.
        \end{enumerate}
        In particular, if $|\mathcal F_i|>D_k(n,s)$ for every $i\in[s+1]$, then $\mathcal F_1,\ldots,\mathcal F_{s+1}$ have a rainbow matching.
\end{corollary}

The rainbow Hilton--Milner problem asks for the largest possible value of $\min_{i\in[s+1]}|\mathcal F_i|$ among systems $\mathcal F_1,\ldots,\mathcal F_{s+1}\subseteq\binom{[n]}k$ with neither a rainbow matching nor a common $s$-cover.
For integers $k\ge2$, $s\ge1$ and $n\ge k(s+1)$, the families $\mathcal A_j$ considered by Lu, Wang and Yu~\cite{LuWangYuRainbowStability} are defined for $2\le j\le k$ by
\[
        \mathcal A_j\coloneqq\left\{E\in\binom{[n]}k:|E\cap[j(s+1)-1]|\ge j\right\}.
\]
Let $g_k(n,s)\coloneqq\max\{\mathrm{HM}_k(n,s),|\mathcal A_2|,\ldots,|\mathcal A_k|\}$.
Lu, Wang and Yu posed the following rainbow Hilton--Milner conjecture.

\begin{conjecture}[Lu, Wang and Yu {\cite[Conjecture~6.1]{LuWangYuRainbowStability}}]\label{conj:rainbow-hm}
        Let $k\ge2$, $s\ge1$ and $n\ge k(s+1)$ be integers.
        If $\mathcal F_1,\ldots,\mathcal F_{s+1}\subseteq\binom{[n]}k$ satisfy $|\mathcal F_i|>g_k(n,s)$ for every $i\in[s+1]$, then $\mathcal F_1,\ldots,\mathcal F_{s+1}$ have a rainbow matching or a common $s$-cover.
\end{conjecture}

When all color classes coincide, the problem is to determine the maximum size of a family $\mathcal F\subseteq\binom{[n]}k$ with $\nu(\mathcal F)\le s$ and no $s$-cover.
Hilton and Milner~\cite{HiltonMilner} solved this problem for $s=1$ and $n>2k$, and Bollob\'as, Daykin and Erd\H{o}s~\cite{BDE} solved it for general $s$ and $n>2k^3s$.

For integers $k\ge2$, $s\ge1$ and $n\ge k(s+1)$, choose an $(s-1)$-set $C_0\subseteq[n]$, a vertex $u\in[n]\setminus C_0$ and an edge $E_0\in\binom{[n]\setminus(C_0\cup\{u\})}k$, and define the \emph{Hilton--Milner family}
\begin{equation}\label{eq:hm-family}
        \mathcal H(C_0,u,E_0)
        \coloneqq\mathcal A(C_0)\cup\{E_0\}
        \cup\left\{E\in\binom{[n]\setminus C_0}k:u\in E,\ E\cap E_0\ne\emptyset\right\}.
\end{equation}
As stated in \cref{lem:hm-constructions}, the family $\mathcal H(C_0,u,E_0)$ has matching number at most $s$, has no $s$-cover and has size $\mathrm{HM}_k(n,s)$.

Lu, Wang and Yu~\cite{LuWangYuRainbowStability} proved \cref{conj:rainbow-hm} for fixed $k$, sufficiently large $s$ and $n>2k(s+1)$.
Their result also allows color classes of different uniformities at most $k$.
For every $s\ge1$ and $n\ge2k^3s$, they obtained the conclusion of \cref{conj:rainbow-hm} with $\mathrm{HM}_k(n,s)$ in place of $g_k(n,s)$.
Despite this progress, \cref{conj:rainbow-hm} remains open in general.
For fixed $k\ge3$ and sufficiently large $s$, neither result of Lu, Wang and Yu applies when $k(s+1)\le n\le2k(s+1)$.

Since $\mathcal A_k=\binom{[k(s+1)-1]}k$, we have $g_k(n,s)\ge h_k(n,s)$, where
\begin{equation}\label{eq:rainbow-hm-threshold}
        h_k(n,s)\coloneqq\max\left\{\binom{k(s+1)-1}k,\ \mathrm{HM}_k(n,s)\right\}.
\end{equation}
As a second application of \cref{thm:rainbow-structure}, we prove the following stronger form of \cref{conj:rainbow-hm}.

\begin{corollary}\label{cor:rainbow-hm}
        Let $k\ge3$, $s\ge s_0(k)$ and $n\ge k(s+1)$ be integers, where $s_0(k)$ is as in \cref{thm:rainbow-structure}.
        Then $g_k(n,s)=h_k(n,s)$.
        Among all systems $\mathcal F_1,\ldots,\mathcal F_{s+1}\subseteq\binom{[n]}k$ with neither a rainbow matching nor a common $s$-cover, the maximum of $\min_{i\in[s+1]}|\mathcal F_i|$ is $h_k(n,s)$.
        Moreover, if $\mathcal F_1,\ldots,\mathcal F_{s+1}\subseteq\binom{[n]}k$ have no rainbow matching and satisfy $|\mathcal F_i|>h_k(n,s)$ for every $i\in[s+1]$, then they have a unique common $s$-cover.
        In particular, \cref{conj:rainbow-hm} holds.
\end{corollary}

We now outline the proof of \cref{thm:rainbow-structure}.
Suppose that $\mathcal F_1,\ldots,\mathcal F_{s+1}\subseteq\binom{[n]}k$ form a counterexample.
We first show that any two distinct $s$-sets $C,D\subseteq[n]$ satisfy $|\mathcal A(C)\cap\mathcal A(D)|<\mathrm{HM}_k(n,s)$.
Since $|\mathcal F_1|>\mathrm{HM}_k(n,s)$, any common $s$-cover is unique.
Thus, $\mathcal F_1,\ldots,\mathcal F_{s+1}$ have no common $s$-cover.
By \cref{thm:lwy-large-n}, we have $n<2k^3s$.
For $k(s+1)\le n\le(k+\eta)(s+1)$ with $\eta>0$ sufficiently small in terms of $k$, the size of each color class alone guarantees that it misses few edges of the clique on $[k(s+1)-1]$.
Thus, \cref{lem:local-clique} gives \textup{(ii)} of \cref{thm:rainbow-structure}, a contradiction.

In the remaining range $(k+\eta)(s+1)<n<2k^3s$, repeated simultaneous shifts, defined in \cref{sec:preliminaries}, produce a sequence of systems ending in one whose color classes are all shifted.
Since simultaneous shifts preserve the size of each color class, the same argument shows that every system in this sequence has at most one common $s$-cover.
We consider the last system $(\mathcal H_1,\ldots,\mathcal H_{s+1})$ in this sequence that has no common $s$-cover and whose color classes do not all coincide with a clique on $k(s+1)-1$ vertices.
If some $\mathcal H_i$ is not shifted, let $(\mathcal H'_1,\ldots,\mathcal H'_{s+1})$ be the next system in this sequence.
By the choice of $(\mathcal H_1,\ldots,\mathcal H_{s+1})$, the families $\mathcal H'_1,\ldots,\mathcal H'_{s+1}$ satisfy \textup{(i)} or \textup{(ii)}.
In case \textup{(ii)}, \cref{lem:reverse-shift-clique} implies that $\mathcal H_1,\ldots,\mathcal H_{s+1}$ also satisfy \textup{(ii)}, a contradiction.
Thus, $\mathcal H'_1,\ldots,\mathcal H'_{s+1}$ have a common $s$-cover $S$.
Since $\mathcal H'_i\subseteq\mathcal A(S)$ and $|\mathcal H'_i|>\mathrm{HM}_k(n,s)$, each $\mathcal H'_i$ misses only $O_k(n^{k-1})$ edges of $\mathcal A(S)$.
A single shift moves at most $\binom{n-2}{k-1}$ edges in each color class, so each $\mathcal H_i$ also misses only $O_k(n^{k-1})$ edges of $\mathcal A(S)$.
Since $\mathcal H_1,\ldots,\mathcal H_{s+1}$ have no rainbow matching, \cref{cor:rainbow-hm-local-cover} gives a common $s$-cover, contrary to the choice of $\mathcal H_1,\ldots,\mathcal H_{s+1}$.
Thus, every $\mathcal H_i$ is shifted.

To reduce to a single family, we first set aside the initial segment $[p]$ with $p=\lceil n^{2/3}\rceil$.
For a suitable positive integer $r$ small compared with $s$, let $\mathcal G$ consist of the edges avoiding $[p]$ that occur in at least $r$ colors.
After deleting $[p]$, each color class still contains a matching of size close to $s$.
Suppose that $\mathcal G$ contains a matching of size $s+r+1$.
We assign each edge of this matching weight $1/(s+r+1)$ in $r$ of its colors and distribute the remaining weight in each color uniformly over a large matching in that color class.
With a suitable choice of $r$, choosing one edge of each color independently according to these weights uses each vertex at most once in expectation.
Since the chosen edges avoid $[p]$, an initial segment $[j]$ with $j>p$ contains at most $j-p$ of their vertices in expectation, counted with multiplicity.
Hoeffding's inequality and a union bound then give a choice for which every $[j]$ contains at most $j$ such vertices.
Listing these $k(s+1)$ vertices in nondecreasing order and replacing each by its position moves no vertex to a larger label, so shiftedness gives a rainbow matching, a contradiction.
Thus, $\nu(\mathcal G)\le s+r$.
Counting the edges discarded in forming $\mathcal G$, we show that $|\mathcal G|$ is close to $D_k(n,s+r)$.
We can therefore apply \cref{prop:uniform-stability} with $s+r$ in place of $s$.
By deleting $r$ vertices from the covering set or $kr$ vertices from the vertex set of the clique, we deduce that the families $\mathcal H_i$ are close on average to $\mathcal A(S)$ for some $s$-set $S$ or to $\binom Qk$ for some $(k(s+1)-1)$-set $Q$.
In the first case, \cref{cor:rainbow-hm-local-cover} gives a common $s$-cover.
In the second case, we show that $n\le(k+1/2)(s+1)$ and then apply \cref{lem:local-clique} to deduce that all the families coincide with a clique.
Either conclusion contradicts the choice of $\mathcal H_1,\ldots,\mathcal H_{s+1}$.

In \cref{sec:preliminaries}, we collect the properties of simultaneous shifts and the results used in the proof.
In \cref{sec:local-clique}, we prove \cref{lem:reverse-shift-clique,lem:local-clique}.
We prove \cref{thm:rainbow-structure} in \cref{sec:main-proof}.
In \cref{sec:corollaries}, we deduce \cref{cor:rainbow-emc,cor:rainbow-hm} and verify the sharpness of the lower bounds in \cref{thm:rainbow-structure}.

\section{Preliminaries}\label{sec:preliminaries}

For a $k$-graph $\mathcal F$ on $V$ and $U\subseteq V$, write $\mathcal F[U]\coloneqq\mathcal F\cap\binom Uk$ for the induced subfamily on $U$, and write $\mathcal F\triangle\mathcal G$ for the symmetric difference of two families $\mathcal F$ and $\mathcal G$.
A \emph{partial rainbow matching} in $\mathcal F_1,\ldots,\mathcal F_{s+1}$ is a collection $(E_i)_{i\in I}$ of pairwise disjoint edges with $I\subseteq[s+1]$ and $E_i\in\mathcal F_i$ for each $i\in I$.
For a matching or partial rainbow matching $M$, write $V(M)$ for the union of its edges and $|M|$ for its number of edges.
Throughout, subscripts in $O$ and $\Omega$ notation indicate the parameters on which the implicit positive constants may depend, and we write $a\ll b$ to mean that $a$ is chosen sufficiently small in terms of $b$ and all parameters to its right.

For distinct $a,b\in[n]$, the \emph{shift} $S_{ab}$ acts on a family $\mathcal F\subseteq\binom{[n]}k$ as follows.
For each $E\in\mathcal F$ with $b\in E$ and $a\notin E$, replace $E$ by $(E\setminus\{b\})\cup\{a\}$ if the latter set is absent from $\mathcal F$.
Leave all other edges unchanged and denote the resulting family by $S_{ab}(\mathcal F)$.
Unless otherwise specified, we only use shifts $S_{ab}$ with $a<b$.
A family $\mathcal F$ is \emph{shifted} if $S_{ab}(\mathcal F)=\mathcal F$ for every $1\le a<b\le n$.
A \emph{simultaneous shift} applies the same shift $S_{ab}$ to every color class, replacing $(\mathcal F_1,\ldots,\mathcal F_{s+1})$ by $(S_{ab}(\mathcal F_1),\ldots,S_{ab}(\mathcal F_{s+1}))$.
We first establish some properties of a simultaneous shift.

\begin{proposition}\label{prop:shifting}
        Let $\mathcal F_1,\ldots,\mathcal F_{s+1}\subseteq\binom{[n]}k$.
        The following statements hold.
        \begin{enumerate}[label=\textup{(\roman*)},leftmargin=*,itemsep=0pt]
                \item For any distinct $a,b\in[n]$, the simultaneous shift $S_{ab}$ preserves the size of each color class.
                If the original system has no rainbow matching, then the resulting system has none.
                \item At each step, apply any simultaneous shift $S_{ab}$ with $a<b$ that changes at least one color class, if one exists.
                After finitely many steps every color class is shifted.
                \item Let $i\in[s+1]$.
                Suppose that $\mathcal F_i$ is shifted and $\{x_1<\cdots<x_k\}\in\mathcal F_i$.
                If $\{y_1<\cdots<y_k\}\subseteq[n]$ satisfies $y_j\le x_j$ for every $j\in[k]$, then $\{y_1,\ldots,y_k\}\in\mathcal F_i$.
        \end{enumerate}
\end{proposition}

\begin{proof}
        For \textup{(i)}, fix distinct $a,b\in[n]$.
        In each color class, $S_{ab}$ replaces distinct edges by distinct edges absent from that class, so the size is unchanged.
        Suppose for a contradiction that the original system has no rainbow matching but the resulting families have a rainbow matching $E_1,\ldots,E_{s+1}$ with $E_i\in S_{ab}(\mathcal F_i)$ for each $i\in[s+1]$.
        Some index $i$ satisfies $E_i\notin\mathcal F_i$, since otherwise the same edges would form a rainbow matching in the original system.
        Every edge introduced by the shift contains $a$ and avoids $b$, so the disjointness of the edges implies that $i$ is unique.
        Replace $E_i$ by $(E_i\setminus\{a\})\cup\{b\}\in\mathcal F_i$.
        If some other edge $E_j$ contains $b$, then it avoids $a$ and was retained by $S_{ab}$, so $(E_j\setminus\{b\})\cup\{a\}\in\mathcal F_j$.
        In this case, replace $E_j$ by $(E_j\setminus\{b\})\cup\{a\}$ as well.
        The resulting edges are pairwise disjoint and form a rainbow matching in the original system, a contradiction.
        Thus, $S_{ab}(\mathcal F_1),\ldots,S_{ab}(\mathcal F_{s+1})$ have no rainbow matching.

        For \textup{(ii)}, since $a<b$, each simultaneous shift $S_{ab}$ that changes at least one color class strictly decreases the nonnegative integer $\sum_{i=1}^{s+1}\sum_{E\in\mathcal F_i}\sum_{v\in E}v$.
        When no such shift is possible, every color class is shifted.

        For \textup{(iii)}, replace $x_j$ by $y_j$ for each $j$ with $y_j<x_j$, in increasing order of $j$.
        At each step, the earlier entries are smaller than $y_j$ and the later entries are larger than $x_j$.
        Thus, $y_j$ is absent from the current edge, and shiftedness ensures that the new edge belongs to $\mathcal F_i$.
\end{proof}

We use the following bound on the size of a single family with matching number at most $s$.

\begin{theorem}[Chi, Sun and Wang~{\cite[Theorem~1.1]{CSW2026v2}}]\label{thm:emc}
        Fix an integer $k\ge3$.
        There exists an integer $s_{\mathrm{EMC}}=s_{\mathrm{EMC}}(k)$ such that for all integers $s\ge s_{\mathrm{EMC}}$ and $n\ge k(s+1)$, every family $\mathcal F\subseteq\binom{[n]}k$ with $\nu(\mathcal F)\le s$ satisfies $|\mathcal F|\le D_k(n,s)$.
\end{theorem}

The following stability result describes families of size close to $D_k(n,s)$ when $n/s$ is bounded.
For $k\ge3$, let $\beta_k$ be the unique real number in $(0,1/k)$ satisfying $1-(1-\beta_k)^k=(k\beta_k)^k$.

\begin{proposition}[Chi, Sun and Wang~{\cite[Proposition~5.3]{CSW2026v2}}]\label{prop:uniform-stability}
        Fix an integer $k\ge3$ and a real number $L>k$.
        For every $\varepsilon>0$ and $\xi>0$, there exist $\delta=\delta(k,L,\varepsilon,\xi)>0$ and an integer $s_0=s_0(k,L,\varepsilon,\xi)$ such that the following holds for all integers $s\ge s_0$ and $n$ with $k(s+1)\le n\le Ls$.
        Let $\mathcal F\subseteq\binom{[n]}k$ satisfy $\nu(\mathcal F)\le s$ and $|\mathcal F|\ge D_k(n,s)-\delta n^k$.
        Then the following statements hold.
        \begin{enumerate}[label=\textup{(\roman*)},leftmargin=*,itemsep=0pt]
                \item If $n\ge(\beta_k^{-1}+\xi)s$, then $|\mathcal F\triangle\mathcal A(S)|\le\varepsilon n^k$ for some $s$-set $S\subseteq[n]$.
                \item If $n\le(\beta_k^{-1}-\xi)s$, then $\left|\mathcal F\triangle\binom Qk\right|\le\varepsilon n^k$ for some $(k(s+1)-1)$-set $Q\subseteq[n]$.
                \item If $(\beta_k^{-1}-\xi)s<n<(\beta_k^{-1}+\xi)s$, then either $|\mathcal F\triangle\mathcal A(S)|\le\varepsilon n^k$ for some $s$-set $S\subseteq[n]$ or $\left|\mathcal F\triangle\binom Qk\right|\le\varepsilon n^k$ for some $(k(s+1)-1)$-set $Q\subseteq[n]$.
        \end{enumerate}
\end{proposition}

For systems of $k$-uniform families, we use two results of Lu, Wang and Yu~\cite{LuWangYuRainbowStability}.
The first applies when $n$ is large compared with $s$.

\begin{theorem}[Lu, Wang and Yu~{\cite[Corollary~3.4]{LuWangYuRainbowStability}}]\label{thm:lwy-large-n}
        Fix integers $k\ge3$ and $s\ge1$, and let $n\ge2k^3s$.
        If $\mathcal F_1,\ldots,\mathcal F_{s+1}\subseteq\binom{[n]}k$ satisfy $|\mathcal F_i|>\mathrm{HM}_k(n,s)$ for every $i\in[s+1]$, then $\mathcal F_1,\ldots,\mathcal F_{s+1}$ have a rainbow matching or a common $s$-cover.
\end{theorem}

The second result concerns systems close to a cover family.
Given $\mathcal F_1,\ldots,\mathcal F_{s+1}\subseteq\binom{[n]}k$, introduce distinct \emph{color vertices} $z_1,\ldots,z_{s+1}$ outside $[n]$, one for each color.
On the vertex set $[n]\cup\{z_1,\ldots,z_{s+1}\}$, define the $(k+1)$-graphs
\[
        \mathcal H=\bigcup_{i=1}^{s+1}\{\{z_i\}\cup E:E\in\mathcal F_i\}
        \text{ and }
        \mathcal H_0=\bigcup_{i=1}^{s+1}\{\{z_i\}\cup E:E\in\mathcal A([s])\}.
\]
Following Lu, Wang and Yu~\cite{LuWangYuRainbowStability}, we say that $\mathcal H$ is \emph{$\varepsilon$-close} to $\mathcal H_0$ if some isomorphic copy $\mathcal H'$ of $\mathcal H$ on the same vertex set satisfies $|\mathcal H_0\setminus\mathcal H'|\le\varepsilon(n+s+1)^{k+1}$.

\begin{lemma}[Lu, Wang and Yu~{\cite[Lemma~4.2]{LuWangYuRainbowStability}}]\label{lem:lwy-close}
        Let $k\ge3$, $s\ge48k^2$ and $n$ be integers, and let $0<\varepsilon\ll\zeta<1$ with $\varepsilon\ll1/k$.
        Suppose that
        \[
                s+1<(1-\zeta)\bigl(1-k(k+1)\sqrt\varepsilon\bigr)n/k.
        \]
        Let $\mathcal F_1,\ldots,\mathcal F_{s+1}\subseteq\binom{[n]}k$ satisfy $|\mathcal F_i|>\mathrm{HM}_k(n,s)$ for every $i\in[s+1]$.
        If $\mathcal H$ is $\varepsilon$-close to $\mathcal H_0$, then $\mathcal H$ has a matching of size $s+1$ or is contained in an isomorphic copy of $\mathcal H_0$.
\end{lemma}

Using \cref{lem:lwy-close}, we obtain the following result.

\begin{corollary}\label{cor:rainbow-hm-local-cover}
        Fix an integer $k\ge3$ and a real number $R>k$.
        There exist $\delta>0$ and an integer $s_0$ such that the following holds for all integers $s\ge s_0$ and $n\ge R(s+1)$.
        Let $\mathcal F_1,\ldots,\mathcal F_{s+1}\subseteq\binom{[n]}k$ satisfy $|\mathcal F_i|>\mathrm{HM}_k(n,s)$ for every $i\in[s+1]$.
        If some $s$-set $S\subseteq[n]$ satisfies
        \[
                \sum_{i=1}^{s+1}|\mathcal A(S)\setminus\mathcal F_i|\le\delta n^{k+1},
        \]
        then $\mathcal F_1,\ldots,\mathcal F_{s+1}$ have a rainbow matching or a common $s$-cover.
\end{corollary}

\begin{proof}
        Choose $0<\zeta<1-k/R$.
        Since $1-\zeta>k/R$, we can choose $0<\varepsilon\ll\min\{\zeta,1/k\}$ such that $(1-\zeta)\bigl(1-k(k+1)\sqrt\varepsilon\bigr)>k/R$.
        Set $\delta=\varepsilon$ and $s_0=48k^2$.
        For $s\ge s_0$ and $n\ge R(s+1)$, we have $s+1\le n/R<(1-\zeta)\bigl(1-k(k+1)\sqrt\varepsilon\bigr)n/k$.

        Relabel the vertices of $[n]$ so that $S=[s]$.
        By the definitions of $\mathcal H$ and $\mathcal H_0$, we have
        \[
                |\mathcal H_0\setminus\mathcal H|
                =\sum_{i=1}^{s+1}|\mathcal A([s])\setminus\mathcal F_i|
                \le\delta n^{k+1}
                \le\varepsilon(n+s+1)^{k+1}.
        \]
        Thus, $\mathcal H$ is $\varepsilon$-close to $\mathcal H_0$, with $\mathcal H'=\mathcal H$ in the definition preceding \cref{lem:lwy-close}.
        Since $|\mathcal F_i|>\mathrm{HM}_k(n,s)$ for every $i\in[s+1]$, \cref{lem:lwy-close} gives a matching of size $s+1$ in $\mathcal H$ or an isomorphic copy of $\mathcal H_0$ containing $\mathcal H$.
        In the first case, the matching uses each color vertex $z_i$ exactly once, so deleting the color vertices gives a rainbow matching in $\mathcal F_1,\ldots,\mathcal F_{s+1}$.
        In the second case, let $\varphi$ be an isomorphism from $\mathcal H_0$ onto a copy containing $\mathcal H$, and set $T=\varphi([s])$.
        Since every edge of $\mathcal H_0$ meets $[s]$, every edge of $\mathcal H$ meets $T$.
        If $T$ contains a color vertex, then choose $z_i\notin T$, which is possible since there are $s+1$ colors.
        For every $E\in\mathcal F_i$, the edge $\{z_i\}\cup E$ of $\mathcal H$ meets $T$, so $E$ meets $T\cap[n]$, a set of size at most $s-1$.
        Since $|T\cap[n]|\le s-1$, at least $\binom{n-s+1}k$ edges of $\binom{[n]}k$ avoid $T\cap[n]$.
        Thus, we have
        \[
                |\mathcal F_i|
                \le\binom nk-\binom{n-s+1}k
                =\binom nk-\binom{n-s}k-\binom{n-s}{k-1}
                <\mathrm{HM}_k(n,s),
        \]
        where the last inequality follows from $n-s>n-s-k\ge k-1$.
        This contradicts our assumption on $|\mathcal F_i|$.
        Thus, $T\subseteq[n]$ and $T$ is a common $s$-cover.
\end{proof}

We use the following form of Hoeffding's inequality.

\begin{theorem}[Hoeffding~\cite{Hoeffding1963}]\label{thm:hoeffding}
        Let $Y_1,\ldots,Y_q$ be independent random variables taking values in $[0,k]$, where $k>0$.
        If $Y=\sum_{i=1}^q Y_i$, then for every $t>0$ we have
        \[
                \Pr(Y-\mathbb E Y\ge t)\le\exp\!\left(-\frac{2t^2}{qk^2}\right).
        \]
\end{theorem}

\section{Stability near a clique}\label{sec:local-clique}

In this section, we prove \cref{lem:reverse-shift-clique,lem:local-clique}.
We first show how to undo a simultaneous shift when all the resulting families coincide with a clique.

\begin{lemma}\label{lem:reverse-shift-clique}
        Let $k\ge3$, $s\ge2$ and $n\ge k(s+1)$ be integers.
        Suppose that $\mathcal F_1,\ldots,\mathcal F_{s+1}\subseteq\binom{[n]}k$ have no rainbow matching, and that for some $1\le a<b\le n$ there is a $(k(s+1)-1)$-set $Q\subseteq[n]$ such that $S_{ab}(\mathcal F_i)=\binom Qk$ for every $i\in[s+1]$.
        Then there is a $(k(s+1)-1)$-set $Q'\subseteq[n]$ such that $\mathcal F_1=\cdots=\mathcal F_{s+1}=\binom{Q'}k$.
\end{lemma}

\begin{proof}
        The shift $S_{ab}$ fixes every edge containing both or neither of $a$ and $b$.
        For each $(k-1)$-set $D\subseteq[n]\setminus\{a,b\}$, it preserves the number of edges of $\mathcal F_i$ in the pair $\{D\cup\{a\},D\cup\{b\}\}$.
        Moreover, if $D\cup\{b\}\in S_{ab}(\mathcal F_i)$, then $D\cup\{a\}\in S_{ab}(\mathcal F_i)$.
        If $a,b\in Q$ or $a,b\notin Q$, then each such pair is full or empty in $\binom Qk$, so $\mathcal F_i=\binom Qk$ for every $i\in[s+1]$.
        If $b\in Q$ and $a\notin Q$, then for any $D\in\binom{Q\setminus\{b\}}{k-1}$ the family $\binom Qk$ contains $D\cup\{b\}$ but not $D\cup\{a\}$.
        This is impossible since $\binom Qk=S_{ab}(\mathcal F_i)$.

        Suppose therefore that $a\in Q$ and $b\notin Q$, and set $W=Q\setminus\{a\}$, so $|W|=k(s+1)-2$.
        Each $\mathcal F_i$ consists of $\binom Wk$ together with exactly one edge $D\cup\{x_i(D)\}$ for each $D\in\binom W{k-1}$, where $x_i(D)\in\{a,b\}$.
        First consider distinct colors $i,j$ and disjoint sets $D_1,D_2\in\binom W{k-1}$.
        If $x_i(D_1)\ne x_j(D_2)$, then the two edges $D_1\cup\{x_i(D_1)\}$ and $D_2\cup\{x_j(D_2)\}$ are disjoint.
        The remaining $k(s-1)$ vertices of $W\setminus(D_1\cup D_2)$ can be partitioned into $s-1$ edges, one for each remaining color, since every color class contains $\binom Wk$.
        Together with the first two edges they form a rainbow matching, contrary to our hypothesis.
        Thus, we have
        \begin{equation}\label{eq:shift-choice}
                x_i(D_1)=x_j(D_2)
                \text{ whenever }i\ne j\text{ and }D_1\cap D_2=\emptyset.
        \end{equation}

        Now let $(i,D_1),(i',D_2)\in[s+1]\times\binom W{k-1}$ be arbitrary.
        Since $s+1\ge3$, choose $\ell\in[s+1]\setminus\{i,i'\}$.
        Since $|W\setminus(D_1\cup D_2)|\ge k(s-1)\ge k>k-1$, choose $D_3\in\binom{W\setminus(D_1\cup D_2)}{k-1}$.
        Since $\ell\notin\{i,i'\}$ and $D_3\cap(D_1\cup D_2)=\emptyset$, applying \eqref{eq:shift-choice} twice gives $x_i(D_1)=x_\ell(D_3)=x_{i'}(D_2)$.
        Hence, $x_i(D)$ takes a common value $x\in\{a,b\}$, and $\mathcal F_1=\cdots=\mathcal F_{s+1}=\binom{W\cup\{x\}}k$.
\end{proof}

\begin{lemma}\label{lem:local-clique}
        Fix an integer $k\ge3$ and a real number $\rho$ with $k<\rho<k\,2^{1/(k-1)}$.
        There exist $\delta>0$ and an integer $s_0$ such that the following holds for all integers $s\ge s_0$ and $n$ with $k(s+1)\le n\le\rho(s+1)$.
        Let $\mathcal F_1,\ldots,\mathcal F_{s+1}\subseteq\binom{[n]}k$ have no rainbow matching and satisfy $|\mathcal F_i|\ge\binom{k(s+1)-1}k$ for every $i\in[s+1]$.
        If some $(k(s+1)-1)$-set $Q_*\subseteq[n]$ satisfies
        \[
                \sum_{i=1}^{s+1}\left|\binom{Q_*}k\setminus\mathcal F_i\right|
                \le\delta(s+1)n^k,
        \]
        then there is a $(k(s+1)-1)$-set $Q\subseteq[n]$ such that $\mathcal F_1=\cdots=\mathcal F_{s+1}=\binom Qk$.
\end{lemma}

\begin{proof}
        Set $\theta=2-(\rho/k)^{k-1}>0$, and choose $\eta,\delta>0$ and an integer $s_0$ satisfying
        \[
                0<\frac1{s_0}\ll\delta\ll\eta\ll\min\left\{\theta,\ \frac1\rho,\ \frac1k\right\}.
        \]
        Let $s\ge s_0$ and $k(s+1)\le n\le\rho(s+1)$, and set $m=k(s+1)-1$.

        After relabelling, we may assume that $Q_*=[m]$.
        By \cref{prop:shifting}\textup{(ii)}, a sequence of simultaneous shifts yields shifted families $\mathcal F'_1,\ldots,\mathcal F'_{s+1}$.
        By \cref{prop:shifting}\textup{(i)}, no system in this sequence has a rainbow matching, and $|\mathcal F'_i|=|\mathcal F_i|\ge\binom mk$ for every $i\in[s+1]$.
        It suffices to show that $\mathcal F'_1=\cdots=\mathcal F'_{s+1}=\binom{[m]}k$.
        Indeed, if all color classes coincide with a clique on $m$ vertices after a simultaneous shift, then by \cref{lem:reverse-shift-clique} they also coincide with a clique on $m$ vertices before the shift.
        We can therefore undo the shifts one at a time.

        Let $d$ be the smallest nonnegative integer such that every partial rainbow matching $P$ in $\mathcal F'_1,\ldots,\mathcal F'_{s+1}$ satisfies
        \begin{equation}\label{eq:clique-budget}
                |V(P)\setminus[m-d]|\le d.
        \end{equation}
        Such an integer exists since every partial rainbow matching has at most $s$ edges, so $ks$ satisfies \eqref{eq:clique-budget}.
        In the rest of the proof, we will show that $d=0$.
        In fact, if $d=0$, then $\mathcal F'_i\subseteq\binom{[m]}k$ for every $i\in[s+1]$, since each $E\in\mathcal F'_i$ by itself forms a partial rainbow matching and hence satisfies $|E\setminus[m]|=0$ by \eqref{eq:clique-budget}.
        Since $|\mathcal F'_i|\ge\binom mk$, we then have $\mathcal F'_i=\binom{[m]}k$ for every $i\in[s+1]$.

        We first show that $d\le\eta(s+1)$.
        Let
        \[
                A=\frac1{s+1}\sum_{i=1}^{s+1}\left|\binom{[m]}k\setminus\mathcal F'_i\right|.
        \]
        Whenever a shift $S_{ab}$ moves an edge contained in $[m]$, we have $a<b\le m$, so it replaces that edge by another edge in $[m]$ that was absent from the same color class.
        Distinct edges moved in that class have distinct images, so the number of edges contained in $[m]$ cannot decrease.
        Since $Q_*=[m]$, the number of edges missing from $\binom{[m]}k$ in each color cannot increase under these shifts.
        Averaging over the colors and using the hypothesis on $Q_*$ and $n\le\rho(s+1)$, we obtain
        \[
                A\le\frac1{s+1}\sum_{i=1}^{s+1}
                \left|\binom{Q_*}k\setminus\mathcal F_i\right|
                \le\delta n^k\le\delta\rho^k(s+1)^k.
        \]

        Set $h=\lceil((s+1)(A+1))^{1/(k+1)}\rceil$ and $Q_0=[k(s+1)-h]=[m-(h-1)]$.
        Since $A\le\delta\rho^k(s+1)^k$ and $1/s_0\ll\delta\ll\eta$, we have $2k\le(s+1)^{1/(k+1)}\le h\le\eta(s+1)$.
        Let $J$ be the set of colors $i\in[s+1]$ for which $\mathcal F'_i$ misses some edge in $\binom{Q_0}k$, and set $q=|J|$.
        If $\mathcal F'_i$ contains a $k$-subset of $[m]\setminus Q_0$, then it contains every $k$-subset of $Q_0$ by \cref{prop:shifting}\textup{(iii)}, since all the vertices of $Q_0$ are smaller.
        Thus, each color in $J$ misses all $\binom{h-1}k$ edges in $[m]\setminus Q_0$.
        It follows that $q\binom{h-1}k\le(s+1)A<h^{k+1}$.
        Since $h\ge2k$, we have $\binom{h-1}k\ge(h/2)^k/k!$, so $q=O_k(h)=O_k(\eta s)$.
        We now use $q=O_k(\eta s)$ to rule out a partial rainbow matching covering at least $h$ vertices outside $Q_0$.

        \begin{claim}\label{clm:clique-coarse-budget}
                We have $d\le h-1$.
        \end{claim}

        \begin{claimproof}
                Suppose for a contradiction that $d\ge h$.
                By the minimality of $d$, \eqref{eq:clique-budget} fails with $h-1$ in place of $d$.
                Since $Q_0=[m-(h-1)]$, there is a partial rainbow matching $P$ in $\mathcal F'_1,\ldots,\mathcal F'_{s+1}$ with $|V(P)\setminus Q_0|\ge h$.
                Take edges of $P$ meeting $[n]\setminus Q_0$ one at a time until they cover at least $h$ vertices outside $Q_0$.
                Since each edge contributes at least one new vertex outside $Q_0$, the resulting partial rainbow matching $M_0$ has at most $h$ edges.
                We extend $M_0$ by adding one edge for each of the $b\le q$ colors in $J$ unused by $M_0$.
                At each step, the current partial rainbow matching $L$ uses at most $k(h+q)$ vertices.
                Thus, at most $k(h+q)\binom{n-1}{k-1}=O_{k,\rho}(\eta s^k)$ edges of the next color $i$ meet $V(L)$.
                Since $|\mathcal F'_i|\ge\binom mk=\Omega_k(s^k)$ and $\eta$ is sufficiently small in terms of $k$ and $\rho$, we can choose an edge of color $i$ disjoint from $V(L)$.
                Denote the resulting partial rainbow matching by $M_1$.
                Set $a=|M_1|=|M_0|+b$, so $a\le h+q=O_k(\eta s)<s+1$ by the choice of $\eta$.
                Since $|V(M_1)\setminus Q_0|\ge|V(M_0)\setminus Q_0|\ge h$, the matching $M_1$ uses at most $ka-h$ vertices of $Q_0$.
                Hence, at least $k(s+1)-h-(ka-h)=k(s+1-a)$ vertices of $Q_0$ are unused.

                Since $M_1$ uses every color in $J$, we have $\binom{Q_0}k\subseteq\mathcal F'_i$ for every unused color $i$.
                Partition $k(s+1-a)$ unused vertices of $Q_0$ into $s+1-a$ sets of size $k$ and assign one to each unused color.
                Together with $M_1$, these sets form a rainbow matching in $\mathcal F'_1,\ldots,\mathcal F'_{s+1}$, contradicting the absence of a rainbow matching after shifting.
                Thus, $d\le h-1$.
                This completes the proof of the claim.
        \end{claimproof}

        By \cref{clm:clique-coarse-budget}, we have $d\le h-1\le\eta(s+1)$.
        Now we show that $d=0$.
        Suppose for a contradiction that $d\ge1$, and set $u=m-d$ and $Q=[u]$.
        Since $d\le\eta(s+1)$ and $\eta(s+1)\ge k+1$ by the choice of $s_0$, we have $u-k\ge(k-2\eta)(s+1)$.

        By the minimality of $d$, \eqref{eq:clique-budget} fails with $d-1$ in place of $d$.
        Since $m-(d-1)=u+1$, some partial rainbow matching $M'$ satisfies $|V(M')\setminus[u+1]|\ge d$.
        On the other hand, \eqref{eq:clique-budget} holds for $d$, so
        \[
                d\le|V(M')\setminus[u+1]|\le|V(M')\setminus Q|\le d,
        \]
        where the middle inequality follows from $Q=[u]\subset[u+1]$.
        Thus, $|V(M')\setminus Q|=d$.
        Moreover, $u+1\notin V(M')$, since otherwise the middle inequality would be strict.
        Let $M$ be obtained from $M'$ by deleting all edges contained in $Q$, and set $S=V(M)\cap Q$.
        Then $V(M)\setminus Q=V(M')\setminus Q$, so $|V(M)\setminus Q|=d$ and $u+1\notin V(M)$.
        Since every edge of $M$ has at least one vertex outside $Q$, we have $|M|\le d$, and hence $|S|=k|M|-d\le(k-1)d$.

        \begin{claim}\label{clm:clique-S-cover}
                For every color $i\in[s+1]$ unused by $M$, every edge $E\in\mathcal F'_i\setminus\binom Qk$ meets $S$.
        \end{claim}

        \begin{claimproof}
                Fix a color $i$ unused by $M$ and suppose that some $E\in\mathcal F'_i\setminus\binom Qk$ avoids $S$.
                The edge $E$ may meet $V(M)$ outside $Q$, so we use shiftedness to find an edge whose only vertex outside $Q$ is $u+1$.
                Since $|Q\setminus(S\cup E)|\ge u-(k-1)d-k\ge k$ by the choices of $\eta$ and $s_0$, we may choose a $(|E\setminus Q|-1)$-set $T\subseteq Q\setminus(S\cup E)$ and set $E^*=(E\cap Q)\cup T\cup\{u+1\}$.
                To obtain $E^*$ from $E$, we replace the smallest vertex of $E\setminus Q$ by $u+1$ and the remaining $|E\setminus Q|-1$ vertices of $E\setminus Q$ by the vertices of $T$.
                Since $T\subseteq Q=[u]$ and $\min(E\setminus Q)\ge u+1$, none of these replacements increases a vertex label.
                Thus, when $E^*$ and $E$ are listed in increasing order, each entry of $E^*$ is at most the corresponding entry of $E$.
                By \cref{prop:shifting}\textup{(iii)}, we have $E^*\in\mathcal F'_i$.
                Moreover, $E\cap Q$ and $T$ lie in $Q\setminus S$, while $u+1\notin V(M)$, so $E^*$ is disjoint from $V(M)$.
                Adjoining $E^*$ in color $i$ to $M$ yields a partial rainbow matching with $d+1$ vertices outside $Q$, contradicting \eqref{eq:clique-budget}.
                Thus, every edge of $\mathcal F'_i$ outside $\binom Qk$ meets $S$.
                This completes the proof of the claim.
        \end{claimproof}

        We next show that for some color $i$ unused by $M$, a set $C\subseteq S$ of size at most $d$ meets all but $O_k(d^2n^{k-2})$ edges of $\mathcal F'_i\setminus\binom Qk$.
        Using only colors unused by $M$, choose a largest partial rainbow matching $N$ whose edges each meet $[n]\setminus Q$ and contain exactly one vertex of $S$.
        Set $C=S\cap V(N)$ and $X=S\cup V(N)$.
        Since each edge of $N$ contains one vertex of $S$ and at least one vertex outside $Q$, \eqref{eq:clique-budget} gives $|C|=|N|\le|V(N)\setminus Q|\le d$, and we have $|X|=|S|+(k-1)|N|\le2(k-1)d$.
        Since $|M|+|N|\le2d\le2\eta(s+1)<s+1$, we fix a color $i\in[s+1]$ used by neither $M$ nor $N$.
        Consider an edge $E\in\mathcal F'_i\setminus\binom Qk$ that avoids $C$.
        By \cref{clm:clique-S-cover}, it meets $S$.
        Suppose that $|E\cap X|=1$.
        The unique vertex of $E$ in $X$ then lies in $S\setminus C$ and hence outside $V(N)$.
        Since $V(N)\subseteq X$, the edge $E$ is disjoint from $V(N)$ and meets $S$ in exactly one vertex.
        Adding $E$ in color $i$ would enlarge $N$ without violating any of its defining conditions, contrary to the maximality of $N$.
        Thus, every edge of $\mathcal F'_i$ outside $\binom Qk$ either meets $C$ or contains at least two vertices of $X$.
        Since $|X|\le2(k-1)d$, at most $\binom{|X|}2\binom{n-2}{k-2}=O_k(d^2n^{k-2})$ edges of $\mathcal F'_i\setminus\binom Qk$ avoid $C$.

        Since $|\mathcal F'_i|\ge\binom mk$ and $m-u=d$, we have
        \[
                \left|\mathcal F'_i\setminus\binom Qk\right|
                \ge\binom mk-\binom uk
                \ge d\binom u{k-1}.
        \]
        The last inequality follows by counting the $k$-subsets of $[m]$ containing exactly one vertex of $[m]\setminus Q$.
        On the other hand, each vertex of $C\subseteq Q$ lies in $\binom{n-1}{k-1}-\binom{u-1}{k-1}$ edges outside $\binom Qk$.
        Together with the bound on the number of edges avoiding $C$, this gives
        \[
                \left|\mathcal F'_i\setminus\binom Qk\right|
                \le d\left(\binom{n-1}{k-1}-\binom{u-1}{k-1}\right)
                   +\binom{|X|}2\binom{n-2}{k-2}.
        \]
        Combining the two bounds on $\left|\mathcal F'_i\setminus\binom Qk\right|$ and dividing by $d\binom u{k-1}$, we obtain
        \[
                2-\frac{k-1}u
                =1+\frac{\binom{u-1}{k-1}}{\binom u{k-1}}
                \le\frac{\binom{n-1}{k-1}}{\binom u{k-1}}
                   +\frac{\binom{|X|}2\binom{n-2}{k-2}}{d\binom u{k-1}}.
        \]
        Since $u-k\ge(k-2\eta)(s+1)$, we have
        \[
                \frac{\binom{n-1}{k-1}}{\binom u{k-1}}
                =\prod_{j=1}^{k-1}\frac{n-j}{u-j+1}
                \le\left(\frac n{u-k}\right)^{k-1}
                \le\left(\frac\rho{k-2\eta}\right)^{k-1}.
        \]
        Recall that $(\rho/k)^{k-1}=2-\theta$.
        Since $\eta$ is sufficiently small in terms of $k$, $\rho$ and $\theta$, we have $\bigl(\rho/(k-2\eta)\bigr)^{k-1}\le2-2\theta/3$.
        For the second term, since $|X|\le2(k-1)d$, $d\le\eta(s+1)$ and $u=\Omega_k(s)$, we have
        \[
                \frac{\binom{|X|}2\binom{n-2}{k-2}}{d\binom u{k-1}}
                =O_{k,\rho}\!\left(\frac ds\right)
                =O_{k,\rho}(\eta)
                \le\frac\theta3
        \]
        by the choice of $\eta$.
        Combining the two estimates, we obtain
        \[
                2-\frac{k-1}u\le 2-\frac{2\theta}3+\frac\theta3=2-\frac\theta3.
        \]
        This implies that $(k-1)/u\ge\theta/3$, a contradiction for sufficiently large $s$ since $u\ge(k-2\eta)(s+1)$.

        Thus, $d=0$ and $\mathcal F'_1=\cdots=\mathcal F'_{s+1}=\binom{[m]}k$.
        Applying \cref{lem:reverse-shift-clique} to the shifts in reverse order gives an $m$-set $Q$ such that $\mathcal F_1=\cdots=\mathcal F_{s+1}=\binom Qk$.
\end{proof}

\section{Proof of Theorem~\ref{thm:rainbow-structure}}\label{sec:main-proof}

In this section, we finish the proof of Theorem~\ref{thm:rainbow-structure}. 
We first choose the constants for the proof.

Fix $k\ge3$.
Set $\rho=k+1/2$.
Since $(\rho/k)^{k-1}=(1+1/(2k))^{k-1}<\mathrm e^{1/2}<2$, we have $k<\rho<k\,2^{1/(k-1)}$.
Let $\delta_{\mathrm{clq}}>0$ and $s_{\mathrm{clq}}$ be given by \cref{lem:local-clique} for $k$ and $\rho$.
Choose $\eta\in(0,1/2)$ with $2\eta/k!\le\delta_{\mathrm{clq}}$, and set $R_1=k+\eta$ and $R_2=2k^3$.
Let $\delta_{\mathrm{cov}}>0$ and $s_{\mathrm{cov}}$ be given by \cref{cor:rainbow-hm-local-cover} for $k$ and $R_1$.

Set $\Delta_k=\rho^k-(\rho-1)^k-k^k$ and $c_1=\Delta_k/(2\,k!\,R_2^k)$.
Since $k\ge3$, the function $y\mapsto y^{k-1}$ is strictly convex on $(0,\infty)$, so its average over $[\rho-1,\rho]=[k-1/2,k+1/2]$ exceeds its value at the midpoint $k$.
Hence,
\[
        \Delta_k
        =k\int_{k-1/2}^{k+1/2}y^{k-1}\,\mathrm dy-k^k>0,
\]
and thus $c_1>0$.

Set $\varepsilon=\min\{\delta_{\mathrm{clq}},\delta_{\mathrm{cov}},c_1/2\}$.
Let $\delta_1>0$ and $s_1$ be given by \cref{prop:uniform-stability} for $k$, $L=R_2$, $\xi=1$ and $\varepsilon/4$ in place of $\varepsilon$.
Choose $\gamma>0$ and an integer $s_0\ge\max\{s_{\mathrm{clq}},s_{\mathrm{cov}},s_1,2s_{\mathrm{EMC}}(k)\}$ satisfying
\[
        0<\frac1{s_0}\ll\gamma\ll\min\left\{\delta_1,\ \varepsilon,\ \frac\eta k,\ \frac1{R_2},\ \frac1k\right\}.
\]

\begin{proof}[\textnormal{\textbf{Proof of \cref{thm:rainbow-structure}}}]
Let $s\ge s_0$ and $n\ge k(s+1)$, and set $m=k(s+1)-1$.
Suppose for a contradiction that $\mathcal F_1,\ldots,\mathcal F_{s+1}\subseteq\binom{[n]}k$ form a counterexample to \cref{thm:rainbow-structure}.

We first show that a common $s$-cover of $\mathcal F_1,\ldots,\mathcal F_{s+1}$, if it exists, is unique.
Suppose that $C$ and $D$ are distinct common $s$-covers.
Then $\mathcal F_1\subseteq\mathcal A(C)\cap\mathcal A(D)$.
Choose $x\in C\setminus D$.
Every edge containing $x$ and avoiding $D$ belongs to $\mathcal A(C)\setminus\mathcal A(D)$.
Thus,
\[
        |\mathcal F_1|
        \le |\mathcal A(C)\cap\mathcal A(D)|
        \le \binom nk-\binom{n-s}k-\binom{n-s-1}{k-1}
        \le \mathrm{HM}_k(n,s)-1,
\]
contrary to $|\mathcal F_1|>\mathrm{HM}_k(n,s)$.
Hence, any common $s$-cover of $\mathcal F_1,\ldots,\mathcal F_{s+1}$ is unique.
Since $\mathcal F_1,\ldots,\mathcal F_{s+1}$ form a counterexample to \cref{thm:rainbow-structure}, they have no common $s$-cover, and their color classes do not all coincide with a clique on $m$ vertices.

If $n\ge2k^3s$, then by \cref{thm:lwy-large-n}, the families $\mathcal F_1,\ldots,\mathcal F_{s+1}$ have a rainbow matching or a common $s$-cover, a contradiction.
Thus, $n<2k^3s<R_2(s+1)$.

We first consider the case that $n\le R_1(s+1)$.
By the choice of $s_0$, we have $s\ge1/\eta$, so $n-m\le\eta(s+1)+1\le2\eta(s+1)\le\frac{2\eta}kn$.
Since $|\mathcal F_i|\ge\binom mk$, every $i\in[s+1]$ satisfies
\[
        \left|\binom{[m]}k\setminus\mathcal F_i\right|
        \le\left|\mathcal F_i\setminus\binom{[m]}k\right|
        \le\binom nk-\binom mk
        \le(n-m)\binom{n-1}{k-1}
        \le\frac{2\eta}{k!}n^k
        \le\delta_{\mathrm{clq}}n^k.
\]
Summing over all colors, we obtain
\[
        \sum_{i=1}^{s+1}\left|\binom{[m]}k\setminus\mathcal F_i\right|
        \le\delta_{\mathrm{clq}}(s+1)n^k.
\]
Since $n\le R_1(s+1)<\rho(s+1)$, we may apply \cref{lem:local-clique} with $Q_*=[m]$ and $\delta=\delta_{\mathrm{clq}}$.
It follows that $\mathcal F_1=\cdots=\mathcal F_{s+1}=\binom Qk$ for some $m$-set $Q$, which gives \textup{(ii)} of \cref{thm:rainbow-structure}, a contradiction.

Hence, it remains to consider $R_1(s+1)<n<2k^3s<R_2(s+1)$.
By \cref{prop:shifting}\textup{(ii)}, we can apply simultaneous shifts to $(\mathcal F_1,\ldots,\mathcal F_{s+1})$ until every color class is shifted.
Let $(\mathcal H_1,\ldots,\mathcal H_{s+1})$ be the last system in this sequence that has no common $s$-cover and whose color classes do not all coincide with a clique on $m$ vertices.
Such a system exists since the original families satisfy both conditions.
By \cref{prop:shifting}\textup{(i)}, the families $\mathcal H_1,\ldots,\mathcal H_{s+1}$ have no rainbow matching and satisfy $|\mathcal H_i|=|\mathcal F_i|$ for every $i\in[s+1]$.
Recall that $D_k(n,s)$ is the maximum of $\binom mk$ and $\binom nk-\binom{n-s}k$.
Moreover, $\binom nk-\binom{n-s}k=\mathrm{HM}_k(n,s)+\binom{n-s-k}{k-1}-1$.
Since $|\mathcal H_i|\ge\binom mk$ and $|\mathcal H_i|>\mathrm{HM}_k(n,s)$, every $i\in[s+1]$ satisfies
\begin{equation}\label{eq:H-near-extremal}
        |\mathcal H_i|>D_k(n,s)-\binom{n-s-k}{k-1}.
\end{equation}

We next show that every $\mathcal H_i$ is shifted.
Otherwise, let $S_{ab}$ be the shift applied to $(\mathcal H_1,\ldots,\mathcal H_{s+1})$ in the sequence and write $\mathcal H'_i=S_{ab}(\mathcal H_i)$ for each $i\in[s+1]$.
By our choice of $(\mathcal H_1,\ldots,\mathcal H_{s+1})$, the families $\mathcal H'_1,\ldots,\mathcal H'_{s+1}$ have a common $s$-cover or all coincide with a clique on $m$ vertices.
In the latter case, \cref{lem:reverse-shift-clique} would imply that the families $\mathcal H_i$ also coincide with a clique on $m$ vertices, contrary to their choice.
Thus, $\mathcal H'_1,\ldots,\mathcal H'_{s+1}$ have a common $s$-cover $S$.

We show that each $\mathcal H_i$ misses few edges of $\mathcal A(S)$.
Since $\mathcal H'_i\subseteq\mathcal A(S)$ and $|\mathcal H'_i|>\mathrm{HM}_k(n,s)$, we have $|\mathcal A(S)\setminus\mathcal H'_i|=\binom nk-\binom{n-s}k-|\mathcal H'_i|<\binom{n-s-k}{k-1}$.
Every edge in $\mathcal H'_i\setminus\mathcal H_i$ contains $a$ and avoids $b$, so $|\mathcal H'_i\setminus\mathcal H_i|\le\binom{n-2}{k-1}$.
Since $\mathcal A(S)\setminus\mathcal H_i\subseteq(\mathcal A(S)\setminus\mathcal H'_i)\cup(\mathcal H'_i\setminus\mathcal H_i)$, we obtain
\[
        |\mathcal A(S)\setminus\mathcal H_i|
        <\binom{n-s-k}{k-1}+\binom{n-2}{k-1}
        \le\delta_{\mathrm{cov}}n^k
\]
for every $i\in[s+1]$, where the last inequality holds for $s_0$ sufficiently large in terms of $k$ and $\delta_{\mathrm{cov}}$.
Summing over $i\in[s+1]$ gives $\sum_{i=1}^{s+1}|\mathcal A(S)\setminus\mathcal H_i|\le\delta_{\mathrm{cov}}(s+1)n^k<\delta_{\mathrm{cov}}n^{k+1}$.
Since $\mathcal H_1,\ldots,\mathcal H_{s+1}$ have no rainbow matching, \cref{cor:rainbow-hm-local-cover} gives a common $s$-cover, contrary to our choice of the system.
Hence, $(\mathcal H_1,\ldots,\mathcal H_{s+1})$ is the final system in the shift sequence, so every $\mathcal H_i$ is shifted.

We next pass from the shifted color classes to a single $k$-graph consisting of edges that occur in many colors.
We will need unused vertices with small labels in the proof of \cref{clm:G-matching}.
We therefore set aside $[p]$, where $p=\lceil n^{2/3}\rceil$.
Set $U=[n]\setminus[p]$ and $\mathcal U_i=\mathcal H_i[U]$ for $i\in[s+1]$.
At most $p\binom{n-1}{k-1}$ edges of each $\mathcal H_i$ meet $[p]$.
Since both $\binom{n-s-k}{k-1}$ and $p\binom{n-1}{k-1}$ are $O_k(n^{k-1/3})$, the choice of $s_0$ in terms of $k$ and $\gamma$ gives
\begin{equation}\label{eq:prefix-loss}
        \binom{n-s-k}{k-1}+p\binom{n-1}{k-1}\le\gamma^2 n^k,
\end{equation}
and hence $|\mathcal U_i|>D_k(n,s)-\gamma^2 n^k$ for every $i\in[s+1]$ by \eqref{eq:H-near-extremal}.

We next show that $\nu(\mathcal U_i)>(1-\gamma)s$ for every $i\in[s+1]$.
Set $a=\lfloor(1-\gamma)s\rfloor$ and $u=\min\{k(a+1)-1,n-s\}$.
By the choices of $\gamma$ and $s_0$, $\gamma\le1/4$ and $\gamma s\ge1$, so $s/2\le a<s$.
Since $n<R_2(s+1)$ and $R_2=2k^3$, we have $s-a\ge\gamma s=\Omega_k(\gamma n)$.
Moreover, $a+1>s/2$ and $n-s\ge(k-1)s$, so $u=\Omega_k(n)$.
We have $\binom mk-\binom{k(a+1)-1}k\ge k(s-a)\binom{k(a+1)-1}{k-1}$ and $\binom{n-a}k-\binom{n-s}k\ge(s-a)\binom{n-s}{k-1}$.
Each of the two terms defining $D_k(n,a)$ therefore increases by at least $(s-a)\binom u{k-1}$ when $a$ is replaced by $s$.
Taking the maximum gives
\[
        D_k(n,s)-D_k(n,a)
        \ge(s-a)\binom u{k-1}
        =\Omega_k(\gamma n^k)
        >\gamma^2 n^k
\]
since $\gamma$ is sufficiently small in terms of $k$.
Thus, $|\mathcal U_i|>D_k(n,s)-\gamma^2n^k>D_k(n,a)$.
If $\nu(\mathcal U_i)\le a$, then \cref{thm:emc} gives $|\mathcal U_i|\le D_k(n,a)$ since $a\ge s/2\ge s_{\mathrm{EMC}}(k)$ and $n\ge k(a+1)$.
This contradiction shows that $\nu(\mathcal U_i)\ge a+1>(1-\gamma)s$ for every $i\in[s+1]$.

Set $\mu=\min\{s,\min_{i\in[s+1]}\nu(\mathcal U_i)\}$, so each $\mathcal U_i$ contains a $\mu$-matching and $1\le s+1-\mu<\gamma s+1\le2\gamma(s+1)$.
We will keep an edge if it occurs in at least $r$ colors.
We choose $r$ so that the total weight at each vertex is at most $1$ in \cref{clm:G-matching} below, while few edges per color are lost on average.
Let $r=\lceil\sqrt{(s+1)(s+1-\mu)}\rceil$ and $s'=s+r$.
Then $1\le r\le\sqrt{2\gamma}(s+1)+1\le2\sqrt\gamma(s+1)<s+1$ by the choices of $\gamma$ and $s_0$.
Let $\mathcal G\subseteq\binom Uk$ consist of all edges belonging to at least $r$ of the families $\mathcal U_1,\ldots,\mathcal U_{s+1}$.

\begin{claim}\label{clm:G-matching}
        We have $\nu(\mathcal G)\le s'$.
\end{claim}

\begin{claimproof}
        Suppose for a contradiction that $\mathcal G$ contains an $(s'+1)$-matching $M^*$.
        We use $M^*$ and a $\mu$-matching in each color to choose one random edge per color.
        We will then use shiftedness to obtain pairwise disjoint edges in $\mathcal H_1,\ldots,\mathcal H_{s+1}$.

        If we simply chose an edge uniformly at random from a fixed $\mu$-matching in each color, the resulting upper bound on the expected number of chosen edges containing a given vertex would be $(s+1)/\mu>1$.
        We use $M^*$ to reduce this upper bound to at most $1$.

        Assign every edge of each $\mathcal U_i$ initial weight zero.
        For each $E\in M^*$, choose $r$ distinct colors $i\in[s+1]$ with $E\in\mathcal U_i$ and add weight $1/(s'+1)$ to $E$ in each of those colors.
        Let $W_i$ be the resulting total weight in color $i$.
        Since $|M^*|=s'+1$ and each edge of $M^*$ contributes at most $1/(s'+1)$ to color $i$, we have $W_i\le1$ and $\sum_{i=1}^{s+1}W_i=r$.
        Since $M^*$ is a matching, every vertex $v\in U$ lies in at most one edge of $M^*$, and hence receives total weight at most $r/(s'+1)$ from $M^*$ across all colors.
        In each $\mathcal U_i$, add weight $(1-W_i)/\mu$ to each edge of a fixed $\mu$-matching in $\mathcal U_i$.
        Each color now has total edge weight $1$.
        Since a vertex belongs to at most one edge of each such matching, its additional weight over all colors is at most $\sum_{i=1}^{s+1}(1-W_i)/\mu=(s+1-r)/\mu$.

        Let $E_1,\ldots,E_{s+1}$ be independent random edges drawn from these distributions on $\mathcal U_1,\ldots,\mathcal U_{s+1}$.
        Since $\Pr(v\in E_i)$ is the sum of the weights of the edges in $\mathcal U_i$ containing $v$, using $s'+1=s+1+r$ and $r^2\ge(s+1)(s+1-\mu)$ gives, for every vertex $v\in U$,
        \[
                \begin{aligned}
                        \sum_{i=1}^{s+1}\Pr(v\in E_i)
                        &\le\frac r{s+1+r}+\frac{s+1-r}\mu \\
                        &=1-\frac{(s+1)\mu-(s+1+r)(s+1-r)}{(s+1+r)\mu} \\
                        &=1-\frac{r^2-(s+1)(s+1-\mu)}{(s+1+r)\mu}
                        \le1.
                \end{aligned}
        \]

        The chosen edges may intersect.
        Our aim is to replace the $k(s+1)$ vertices of $E_1,\ldots,E_{s+1}$, counted with multiplicity, by distinct vertices without increasing any of their labels.
        To this end, we will list all pairs $(i,v)$ with $i\in[s+1]$ and $v\in E_i$ in nondecreasing order of $v$ and replace each occurrence of $v$ by its position in the list.
        This moves no vertex to a larger label provided that for every $j\in[n]$, at most $j$ pairs $(i,v)$ satisfy $v\le j$.
        For each $j\in[n]$, let $X_j=\sum_{i=1}^{s+1}|E_i\cap[j]|$.
        If $j\le p$, then $X_j=0\le j$ since $E_i\subseteq U$ for every $i\in[s+1]$.
        If $j>p$, then summing $\sum_{i=1}^{s+1}\Pr(v\in E_i)\le1$ over $v\in[j]\setminus[p]$ gives $\mathbb E X_j\le j-p$.
        In particular, $X_j>j$ requires $X_j-\mathbb E X_j>p$.
        For each $j>p$, the summands $|E_i\cap[j]|$ are independent and take values in $[0,k]$.
        Thus, \cref{thm:hoeffding} with $t=p$ and a union bound over $j$ give
        \[
                \Pr\bigl(X_j>j\text{ for some }j\in[n]\bigr)
                \le n\exp\!\left(-\frac{2p^2}{(s+1)k^2}\right)
                \le n\exp\!\left(-\frac{2n^{1/3}}k\right)<1
        \]
        where the second inequality uses $k(s+1)\le n$ and $p\ge n^{2/3}$.
        The last inequality holds since $n\ge k(s_0+1)$ and $s_0$ is sufficiently large in terms of $k$.

        Fix an outcome with $X_j\le j$ for every $j\in[n]$.
        Order the $k(s+1)$ pairs $(i,v)$ with $i\in[s+1]$ and $v\in E_i$ in nondecreasing order of $v$, breaking ties arbitrarily.
        Write $(i_\ell,x_\ell)$ for the pair in position $\ell$, so $x_1\le\cdots\le x_{k(s+1)}$.
        For every $\ell\in[k(s+1)]$, each $(i_t,x_t)$ with $1\le t\le\ell$ satisfies $x_t\in[x_\ell]$, so $\ell\le X_{x_\ell}\le x_\ell$.
        For each $i\in[s+1]$, set $E'_i=\{\ell\in[k(s+1)]:i_\ell=i\}$ and write $E'_i=\{\ell_1<\cdots<\ell_k\}$.
        The $k$ vertices of $E_i$ are distinct, so $E_i=\{x_{\ell_1}<\cdots<x_{\ell_k}\}$.
        Since $E_i\in\mathcal U_i\subseteq\mathcal H_i$ and $\ell_t\le x_{\ell_t}$ for every $t\in[k]$, \cref{prop:shifting}\textup{(iii)} gives $E'_i\in\mathcal H_i$.
        The sets $E'_1,\ldots,E'_{s+1}$ partition $[k(s+1)]$ and hence form a rainbow matching in $\mathcal H_1,\ldots,\mathcal H_{s+1}$, contrary to our choice of these families.
        Thus, $\mathcal G$ contains no $(s'+1)$-matching, so $\nu(\mathcal G)\le s'$.
        This completes the proof of the claim.
\end{claimproof}

To apply \cref{prop:uniform-stability} to $\mathcal G$ with $s'$ in place of $s$, we compare $|\mathcal G|$ with $D_k(n,s')$.
Every edge in $\binom Uk\setminus\mathcal G$ lies in at most $r-1$ of the families $\mathcal U_i$, so
\begin{equation}\label{eq:discarded-edges}
        \frac1{s+1}\sum_{i=1}^{s+1}|\mathcal U_i\setminus\mathcal G|
        \le\frac{r-1}{s+1}\binom nk
        \le\frac{2\sqrt\gamma}{k!}n^k
        \le\sqrt\gamma\,n^k.
\end{equation}
By averaging, some $i\in[s+1]$ satisfies $|\mathcal U_i\setminus\mathcal G|\le\sqrt\gamma\,n^k$.
Recall that $|\mathcal U_i|>D_k(n,s)-\gamma^2n^k$ by \eqref{eq:H-near-extremal} and \eqref{eq:prefix-loss}.
Thus,
\[
        |\mathcal G|
        \ge|\mathcal U_i\cap\mathcal G|
        =|\mathcal U_i|-|\mathcal U_i\setminus\mathcal G|
        >D_k(n,s)-(\gamma^2+\sqrt\gamma)n^k.
\]
By the choice of $\gamma$, we have $2k\sqrt\gamma\le\eta$.
Since $1\le r\le2\sqrt\gamma(s+1)$, we have $k(s'+1)\le k(1+2\sqrt\gamma)(s+1)\le R_1(s+1)<n<R_2(s+1)\le R_2s'$.
Every edge gained by enlarging an $s$-set by $r$ vertices in the cover family or an $m$-set by $kr$ vertices in the clique contains a new vertex.
Since $r\le2\sqrt\gamma(s+1)\le\frac{2\sqrt\gamma}kn$ and $k\ge3$, either family gains at most
\[
        kr\binom{n-1}{k-1}\le\frac{2\sqrt\gamma}{(k-1)!}n^k\le\sqrt\gamma\,n^k
\]
edges.
In particular, $D_k(n,s')-D_k(n,s)\le\sqrt\gamma\,n^k$, so
\[
        |\mathcal G|\ge D_k(n,s')-(\gamma^2+2\sqrt\gamma)n^k\ge D_k(n,s')-\delta_1 n^k,
\]
where the last inequality holds by the choice of $\gamma$ in terms of $\delta_1$.
We now regard $\mathcal G$ as a $k$-graph on $[n]$ by including the vertices of $[p]$ as isolated vertices.
By \cref{clm:G-matching}, we have $\nu(\mathcal G)\le s'$.
Since $s'\ge s\ge s_1$, $k(s'+1)\le n\le R_2s'$ and $|\mathcal G|\ge D_k(n,s')-\delta_1n^k$, we may apply \cref{prop:uniform-stability} with $s'$ in place of $s$, $L=R_2$, $\xi=1$ and $\varepsilon/4$ in place of $\varepsilon$.
In all three cases, we obtain a cover family or a clique $\mathcal B'$ with $|\mathcal G\triangle\mathcal B'|\le(\varepsilon/4)n^k$.
If $\mathcal B'=\mathcal A(S')$ for an $s'$-set $S'$, then delete $r$ vertices from $S'$ to obtain an $s$-set $S$ and let $\mathcal B=\mathcal A(S)$.
If $\mathcal B'=\binom{Q'}k$ for a $(k(s'+1)-1)$-set $Q'$, then delete $kr$ vertices from $Q'$ to obtain an $m$-set $Q$ and let $\mathcal B=\binom Qk$.
In either case, $\mathcal B\subseteq\mathcal B'$ and every edge of $\mathcal B'\setminus\mathcal B$ contains at least one of the deleted vertices.
Thus, $|\mathcal B'\triangle\mathcal B|\le kr\binom{n-1}{k-1}\le\sqrt\gamma\,n^k$.
By the triangle inequality, $|\mathcal G\triangle\mathcal B|\le(\varepsilon/4+\sqrt\gamma)n^k$.

For every $i\in[s+1]$, we have
\[
        \mathcal H_i\setminus\mathcal B
        \subseteq(\mathcal H_i\setminus\mathcal U_i)
        \cup(\mathcal U_i\setminus\mathcal G)
        \cup(\mathcal G\setminus\mathcal B).
\]
By \eqref{eq:prefix-loss}, we have $|\mathcal H_i\setminus\mathcal U_i|\le p\binom{n-1}{k-1}\le\gamma^2n^k$.
Averaging over the colors and using \eqref{eq:discarded-edges} and $|\mathcal G\triangle\mathcal B|\le(\varepsilon/4+\sqrt\gamma)n^k$, we obtain
\[
        \frac1{s+1}\sum_{i=1}^{s+1}|\mathcal H_i\setminus\mathcal B|
        \le\left(\gamma^2+2\sqrt\gamma+\frac\varepsilon4\right)n^k.
\]
By the definition of $D_k(n,s)$, we have $|\mathcal B|\le D_k(n,s)$, while \eqref{eq:H-near-extremal} and \eqref{eq:prefix-loss} give $|\mathcal H_i|>D_k(n,s)-\gamma^2 n^k$.
Substituting these bounds into $|\mathcal H_i\triangle\mathcal B|=2|\mathcal H_i\setminus\mathcal B|+|\mathcal B|-|\mathcal H_i|$ and averaging gives
\begin{equation}\label{eq:H-avg-close}
        \frac1{s+1}\sum_{i=1}^{s+1}|\mathcal H_i\triangle\mathcal B|
        \le\left(3\gamma^2+4\sqrt\gamma+\frac\varepsilon2\right)n^k
        \le\varepsilon n^k
\end{equation}
by the choice of $\gamma$ in terms of $\varepsilon$.

If $\mathcal B=\mathcal A(S)$, then by \eqref{eq:H-avg-close}, we have $\sum_{i=1}^{s+1}|\mathcal A(S)\setminus\mathcal H_i|\le\varepsilon(s+1)n^k<\varepsilon n^{k+1}\le\delta_{\mathrm{cov}}n^{k+1}$.
Since $n>R_1(s+1)$ and the families $\mathcal H_1,\ldots,\mathcal H_{s+1}$ have no rainbow matching, they have a common $s$-cover by \cref{cor:rainbow-hm-local-cover}.
This contradicts the choice of $\mathcal H_1,\ldots,\mathcal H_{s+1}$, so the cover case is impossible.

It remains to consider $\mathcal B=\binom Qk$ for an $m$-set $Q\subseteq[n]$.
By \eqref{eq:H-avg-close}, we have $\sum_{i=1}^{s+1}\left|\binom Qk\setminus\mathcal H_i\right|\le\varepsilon(s+1)n^k\le\delta_{\mathrm{clq}}(s+1)n^k$.
Thus, the families $\mathcal H_i$ satisfy the hypothesis on missing edges in \cref{lem:local-clique} with $Q_*=Q$ and $\delta=\delta_{\mathrm{clq}}$.
It remains to verify that $n\le\rho(s+1)$.
Averaging $|\mathcal H_i|\le\binom mk+\left|\mathcal H_i\triangle\binom Qk\right|$ over $i\in[s+1]$ and using \eqref{eq:H-near-extremal}, \eqref{eq:prefix-loss} and \eqref{eq:H-avg-close}, we obtain
\[
        D_k(n,s)-\binom mk
        <\varepsilon n^k+\gamma^2 n^k
        <c_1 n^k,
\]
since $\varepsilon\le c_1/2$ and $\gamma\ll\varepsilon$.

\goodbreak
\begin{claim}\label{clm:n-upper-rho}
        We have $n\le\rho(s+1)$.
\end{claim}

\begin{claimproof}
        Suppose for a contradiction that $x=n/(s+1)>\rho$.
        Since $y\mapsto y^k-(y-1)^k$ is strictly increasing on $[1,\infty)$, we have $x^k-(x-1)^k-k^k>\rho^k-(\rho-1)^k-k^k=\Delta_k$.
        Using $n-s=(x-1)(s+1)+1$ and $m=k(s+1)-1$, we have
        \[
                \binom nk-\binom{n-s}k-\binom mk
                =\frac{x^k-(x-1)^k-k^k}{k!}(s+1)^k+O_k(n^{k-1}).
        \]
        Since $n<R_2(s+1)$ and $c_1=\Delta_k/(2\,k!\,R_2^k)$, the leading term exceeds $\Delta_k(s+1)^k/k!>2c_1n^k$.
        Since $s_0$ is sufficiently large in terms of $k$ and $c_1$ and $n\ge k(s_0+1)$, the error term $O_k(n^{k-1})$ has absolute value at most $c_1n^k$.
        Hence, $D_k(n,s)-\binom mk\ge\binom nk-\binom{n-s}k-\binom mk>c_1n^k$, contradicting the strict upper bound $D_k(n,s)-\binom mk<c_1n^k$.
        Thus, $n\le\rho(s+1)$.
        This completes the proof of the claim.
\end{claimproof}

Since $n\le\rho(s+1)$ by \cref{clm:n-upper-rho}, we may apply \cref{lem:local-clique} with $Q_*=Q$.
It follows that $\mathcal H_1=\cdots=\mathcal H_{s+1}=\binom{Q'}k$ for some $m$-set $Q'$, contrary to the choice of $\mathcal H_1,\ldots,\mathcal H_{s+1}$.
Both alternatives for $\mathcal B$ are therefore impossible, which proves \cref{thm:rainbow-structure}.
\end{proof}

\section{Corollaries and sharpness of Theorem~\ref{thm:rainbow-structure}}\label{sec:corollaries}

We use the following lemma to establish the lower bound in \cref{cor:rainbow-hm} and to show that the second lower bound in \cref{thm:rainbow-structure} is sharp.

\begin{lemma}[Frankl and Kupavskii~{\cite[Section~1.1]{FranklKupavskii2019}}]\label{lem:hm-constructions}
        Let $k\ge2$, $s\ge1$ and $n\ge k(s+1)$ be integers.
        For $2\le j\le k$, let $\mathcal A_j=\{E\in\binom{[n]}k:|E\cap[j(s+1)-1]|\ge j\}$.
        Let $\mathcal H(C_0,u,E_0)$ be the Hilton--Milner family defined in \eqref{eq:hm-family}, where $C_0\subseteq[n]$ is an $(s-1)$-set, $u\in[n]\setminus C_0$ and $E_0\in\binom{[n]\setminus(C_0\cup\{u\})}k$.
        Then each of the families $\mathcal A_2,\ldots,\mathcal A_k$ and $\mathcal H(C_0,u,E_0)$ has matching number at most $s$ and no $s$-cover.
        Moreover, $|\mathcal H(C_0,u,E_0)|=\mathrm{HM}_k(n,s)$.
\end{lemma}

\subsection{Proofs of Corollaries~\ref{cor:rainbow-emc} and~\ref{cor:rainbow-hm}}

\begin{proof}[\textnormal{\textbf{Proof of \cref{cor:rainbow-emc}}}]
        Let $\mathcal F_1,\ldots,\mathcal F_{s+1}\subseteq\binom{[n]}k$ have no rainbow matching and satisfy $|\mathcal F_i|\ge D_k(n,s)$ for every $i\in[s+1]$.
        Since $n-s-k\ge(k-1)s\ge k$, we have
        \[
                D_k(n,s)-\mathrm{HM}_k(n,s)
                \ge\binom{n-s-k}{k-1}-1>0.
        \]
        Also, $D_k(n,s)\ge\binom{k(s+1)-1}k$.
        Thus, by \cref{thm:rainbow-structure}, all color classes are contained in the same family $\mathcal B$, either $\mathcal A(S)$ for some $s$-set $S$ or $\binom Qk$ for some $(k(s+1)-1)$-set $Q$.
        In either case, $D_k(n,s)\le|\mathcal F_i|\le|\mathcal B|\le D_k(n,s)$ for every $i$, so all color classes equal $\mathcal B$ and $|\mathcal B|=D_k(n,s)$.
        In particular, if $|\mathcal F_i|>D_k(n,s)$ for every $i$, then the families must have a rainbow matching, since otherwise every color class would have exactly $D_k(n,s)$ edges.
        It follows that among systems with no rainbow matching, the maximum of $\min_{i\in[s+1]}|\mathcal F_i|$ is at most $D_k(n,s)$.

        To show that the upper bound $D_k(n,s)$ is attained, we construct a system with no rainbow matching and exactly $D_k(n,s)$ edges in each color class.
        The construction works throughout the range of \cref{conj:rainbow-matching}.
        Let $S\subseteq[n]$ be an $s$-set and let $Q\subseteq[n]$ be a $(k(s+1)-1)$-set.
        Any $s+1$ pairwise disjoint edges of $\mathcal A(S)$ would meet $S$ in at least $s+1>|S|$ distinct vertices.
        Similarly, any $s+1$ pairwise disjoint edges of $\binom Qk$ would cover $k(s+1)>|Q|$ vertices of $Q$.
        Thus, taking every color class equal to the larger of $\mathcal A(S)$ and $\binom Qk$ attains $D_k(n,s)$ without a rainbow matching, and both choices work in case of a tie.
        Hence, in the range of \cref{thm:rainbow-structure}, the maximum of $\min_{i\in[s+1]}|\mathcal F_i|$ equals $D_k(n,s)$.
        This completes the proof of \cref{cor:rainbow-emc}.
\end{proof}

\begin{proof}[\textnormal{\textbf{Proof of \cref{cor:rainbow-hm}}}]
        Recall from \eqref{eq:rainbow-hm-threshold} that
        \[
                h_k(n,s)=\max\left\{\binom{k(s+1)-1}k,\ \mathrm{HM}_k(n,s)\right\}.
        \]
        Let $\mathcal F_1,\ldots,\mathcal F_{s+1}\subseteq\binom{[n]}k$ have no rainbow matching and satisfy $|\mathcal F_i|>h_k(n,s)$ for every $i\in[s+1]$.
        Then the hypotheses of \cref{thm:rainbow-structure} hold.
        Alternative \textup{(ii)} of \cref{thm:rainbow-structure} would give $|\mathcal F_i|=\binom{k(s+1)-1}k\le h_k(n,s)$ for every $i$, contrary to our assumption.
        Thus, alternative \textup{(i)} of \cref{thm:rainbow-structure} holds, and hence the families $\mathcal F_1,\ldots,\mathcal F_{s+1}$ have a unique common $s$-cover.

        Consequently, if $\mathcal F_1,\ldots,\mathcal F_{s+1}$ have neither a rainbow matching nor a common $s$-cover, then $|\mathcal F_i|\le h_k(n,s)$ for some $i\in[s+1]$.
        This gives the upper bound $h_k(n,s)$ on $\min_{i\in[s+1]}|\mathcal F_i|$.

        We now prove the lower bound $g_k(n,s)$ for all $k\ge2$, $s\ge1$ and $n\ge k(s+1)$.
        Recall that
        \[
                g_k(n,s)=\max\{\mathrm{HM}_k(n,s),|\mathcal A_2|,\ldots,|\mathcal A_k|\}.
        \]
        Let $\mathcal H(C_0,u,E_0)$ be the Hilton--Milner family defined in \eqref{eq:hm-family}.
        Take all $s+1$ color classes equal to a largest family among $\mathcal H(C_0,u,E_0),\mathcal A_2,\ldots,\mathcal A_k$.
        By \cref{lem:hm-constructions}, the chosen family has size $g_k(n,s)$, matching number at most $s$ and no $s$-cover.
        Thus, the construction gives a system with neither a rainbow matching nor a common $s$-cover and with $\min_{i\in[s+1]}|\mathcal F_i|=g_k(n,s)$.

        In the range of \cref{thm:rainbow-structure}, the maximum of $\min_{i\in[s+1]}|\mathcal F_i|$ is therefore at least $g_k(n,s)$ and at most $h_k(n,s)$.
        Since $\mathcal A_k=\binom{[k(s+1)-1]}k$, we have $g_k(n,s)\ge h_k(n,s)$, so the maximum equals $g_k(n,s)=h_k(n,s)$.
        In particular, \cref{conj:rainbow-hm} holds.
\end{proof}

\subsection{Sharpness of the two lower bounds}\label{subsec:sharpness}

To see that both bounds in \cref{thm:rainbow-structure} are sharp as $n$ varies, fix $k\ge3$ and take $s$ sufficiently large.
First let $n=k(s+1)$ and take all color classes equal to $\binom{[n-1]}k\setminus\{E\}$ for some $E\in\binom{[n-1]}k$.
Since $n=k(s+1)$, we have $\binom{n-s}k-\binom{n-1}{k-1}\to\infty$ as $s\to\infty$.
Thus, for sufficiently large $s$, each color class has size
\[
        \binom{n-1}k-1
        =\binom nk-\binom{n-1}{k-1}-1
        >\binom nk-\binom{n-s}k
        \ge\mathrm{HM}_k(n,s).
\]
There is no rainbow matching, since it would use $n$ distinct vertices of $[n-1]$.
Moreover, any $s$-set misses at least $n-1-s>k$ vertices of $[n-1]$, so it misses an edge even after the deletion of $E$.
Thus, neither conclusion of \cref{thm:rainbow-structure} need hold if the first lower bound $|\mathcal F_i|\ge\binom{k(s+1)-1}k$ is replaced by $|\mathcal F_i|\ge\binom{k(s+1)-1}k-1$.

Now let $n$ be sufficiently large in terms of $k$ and $s$.
Take $\mathcal F_1=\cdots=\mathcal F_{s+1}=\mathcal H(C_0,u,E_0)$, where $\mathcal H(C_0,u,E_0)$ is the Hilton--Milner family in \cref{lem:hm-constructions}.
Since $|C_0|=s-1\ge1$, we may fix a vertex $v\in C_0$.
Then $\mathcal A(\{v\})\subseteq\mathcal A(C_0)\subseteq\mathcal H(C_0,u,E_0)$, and hence $\mathrm{HM}_k(n,s)\ge\binom{n-1}{k-1}>\binom{k(s+1)-1}k$.
By \cref{lem:hm-constructions}, the families have neither a rainbow matching nor a common $s$-cover.
Hence, the condition $|\mathcal F_i|>\mathrm{HM}_k(n,s)$ in \cref{thm:rainbow-structure} cannot be replaced by $|\mathcal F_i|\ge\mathrm{HM}_k(n,s)$.

\section*{Note added after preparing this manuscript}
Recently, Iarovikova, Koshelev, Kupavskii, Noskov, Shubin, Sokolov, Terekhov and Tian~\cite{IKK2026} proved the Erd\H{o}s matching conjecture for all sufficiently large $n$, and Wen and Lv~\cite{WenLv2026} proved it for all sufficiently large $s$.
Ling~\cite{LingRainbowEMC} proved both the Erd\H{o}s matching conjecture and its rainbow version for all sufficiently large $k+s$.
Using any one of these three results in place of \cref{thm:emc}, we obtain Theorem~\ref{thm:rainbow-structure} by the same argument.
In particular, with some modifications to the proof, we can use Ling's results to extend Theorem~\ref{thm:rainbow-structure} to all integers $k\ge3$, $s\ge1$ and $n\ge\max\{n_0,k(s+1)\}$, where $n_0$ is an absolute constant.

\section*{Declaration on the use of generative AI}
Generative AI assisted with the organization and language editing of this manuscript and with checking some of the arguments.
The authors take full responsibility for the mathematical content of the present paper.

\end{document}